\documentclass[11pt,reqno]{amsart}
\usepackage[T1]{fontenc}
\usepackage{lmodern,amsmath,amsthm,amssymb,natbib,indentfirst,lineno,setspace,fullpage,enumitem,microtype,needspace}
\usepackage[colorlinks,linkcolor=blue,citecolor=blue,urlcolor=blue]{hyperref}
\setcitestyle{numbers,square,comma}
\hypersetup{pdftitle={The Codegree Threshold for Tight Cycle Decompositions in Uniform Hypergraphs},pdfauthor={}}
\numberwithin{equation}{section}
\setlist{itemsep=0.25em,topsep=0.4em}
\setlist[enumerate]{label=\textup{(\arabic*)}}
\title[The Codegree Threshold for Tight Cycle Decompositions] {The Codegree Threshold for Tight Cycle Decompositions in Uniform Hypergraphs}
\author{Danni Li}
\address{School of Mathematics and Statistics, Beijing Institute of Technology, China}
\email{lidanni\_dany@163.com}

\author{Junxue Zhang}
\address{School of Science, Hebei University of Technology, China}
\email{jxuezhang@163.com}

\date{}
\newtheorem{thm}{Theorem}[section]
\newtheorem{lem}[thm]{Lemma}

\newtheorem{claim}{Claim}[section]

\begin{document}
\begin{abstract}
    Lo, Piga and Sanhueza-Matamala [\emph{J. Combin. Theory Ser. B}, 2024] asked whether the minimum codegree threshold for tight cycle decompositions in $k$-uniform hypergraphs exceeds $\frac{1}{2}$ for some $k\geq4$. We answer this question in the negative by showing that the threshold is exactly $\frac{1}{2}$ for every $k\geq4$. This also confirms the conjecture of Glock, Joos, K\"uhn and Osthus [\emph{Combinatorica}, 2020] on tight Euler tours for all $k\geq4$. Moreover, for every fixed $k\geq4$, we show that the minimum codegree threshold for decompositions into tight cycles of length $\ell$ is $\frac{1}{2}+o(1)$ as $\ell$ tends to infinity. The key ingredient of the proof is a new absorber construction requiring only a linear lower bound on the minimum common codegree of the host hypergraph.
\end{abstract}
\maketitle

\section{Introduction}

\subsection{Tight cycle decompositions}
Suppose $k$ and $\ell$ are integers with $2\leq k<\ell$. A \emph{$k$-uniform hypergraph} $G$, or a \emph{$k$-graph} for short, consists of a vertex set $V(G)$ and an edge set $E(G)\subseteq\binom{V(G)}{k}$. For a set $S\subseteq V(G)$, the \emph{neighborhood} of $S$ in $G$ is defined as $N_G(S):=\{e\setminus S:e\in E(G),\ S\subseteq e\},$ and the \emph{degree} of $S$ in $G$ is defined as $d_G(S):=|N_G(S)|$. The \emph{minimum codegree} of $G$, denoted by $\delta_{k-1}(G)$, is the minimum of $d_G(S)$ over all $(k-1)$-sets $S\subseteq V(G)$. A \emph{tight cycle} of length $\ell$, denoted by $C_{\ell}^k$, is a $k$-graph on $\ell$ distinct vertices $v_1,\ldots,v_{\ell}$ with edge set $\big\{\{v_i,v_{i+1},\ldots,v_{i+k-1}\}:1\leq i\leq \ell\big\},$ where the subscripts are taken modulo $\ell$. A \emph{tight cycle decomposition} of $G$ is a collection of copies of pairwise edge-disjoint tight cycles in $G$ covering every edge of $G$. If all the cycles have length $\ell$, we call such a decomposition a \emph{$C_{\ell}^k$-decomposition} of $G$. We say that $G$ is \emph{$k$-vertex-divisible} if $k\mid d_G(v)$ for every $v\in V(G),$ and that $G$ is \emph{$C_\ell^k$-divisible} if it is $k$-vertex-divisible and $\ell\mid |E(G)|$. Since every tight cycle is $k$-regular, $k$-vertex-divisibility is a necessary condition for the existence of a tight cycle decomposition. Since $C_\ell^k$ has exactly $\ell$ edges, $C_\ell^k$-divisibility is a necessary condition for the existence of a $C_\ell^k$-decomposition. The \emph{minimum codegree thresholds for tight cycle decompositions and $C_\ell^k$-decompositions}, denoted by $\delta_{\mathrm{cycle}}^k$ and $\delta_{C_\ell^k}$, respectively, are defined as the infima of all $\alpha\in[0,1]$ such that for every $\varepsilon>0$, there exists an integer $n_0=n_0(k,\ell,\alpha,\varepsilon)$ such that for every $n\geq n_0$, every $k$-vertex-divisible (resp.\ $C_\ell^k$-divisible) $k$-graph $G$ on $n$ vertices with $\delta_{k-1}(G)\geq(\alpha+\varepsilon)n$ admits a tight cycle decomposition (resp.\ a $C_\ell^k$-decomposition). Determining $\delta_{\mathrm{cycle}}^k$ and $\delta_{C_\ell^k}$ is a fundamental problem in the study of cycle decompositions.

For $k=2$, it is well known that $k$-vertex-divisibility is also sufficient for the existence of a tight cycle decomposition, and hence $\delta_{\mathrm{cycle}}^2=0$. In 1970, Nash-Williams~\cite{NW} conjectured that $\delta_{C_3^2}=\frac{3}{4}$. In 2016, Barber, K\"uhn, Lo and Osthus~\cite{BKLO} determined the decomposition thresholds for even cycles, showing that $\delta_{C_4^2}=\frac{2}{3}$ and $\delta_{C_\ell^2}=\frac{1}{2}$ for every even $\ell\geq 6$. Following the progress on odd cycles by Joos and K\"uhn~\cite{JK} in 2022 and Bryant, Dukes, Horsley, Maenhaut and Montgomery~\cite{BDHMM} in 2026, the exact threshold $\delta_{C_\ell^2}=\frac{\ell}{2\ell-2}$ was established in 2026 by Delcourt and Postle~\cite{DP} for $\ell=3$, Granet and Horsley~\cite{GH} for odd $\ell\geq 73$, and independently by Hou, Hu and Wang~\cite{HHW} and Granet, Horsley and Santrio ~\cite{GHS} for the remaining odd lengths. Consequently, the decomposition thresholds for cycles of every fixed length in graphs are now fully determined. For \(k\geq 3\), the situation is more complicated and much less known. In 2021, Glock, K\"uhn and Osthus~\cite{GKO} conjectured that for every $k\geq 3$, $\delta_{\mathrm{cycle}}^k\leq 1-\frac{1}{k}$. In 2023, Piga and Sanhueza-Matamala~\cite{PS} showed that $\delta_{\mathrm{cycle}}^3=\frac{2}{3}$ and $\delta_{C_\ell^3}=\frac{2}{3}$ whenever $\ell\geq 10^7$ or $\ell\geq 9$ with $3\mid\ell$. In 2024, Lo, Piga and Sanhueza-Matamala ~\cite[Theorems~1.3 and~1.5]{LPS} confirmed the conjecture by establishing that for every $k\geq 3$, $\frac{1}{2} \leq\delta_{\mathrm{cycle}}^k \leq\inf_{\ell>k}\delta_{C_\ell^k} \leq\frac{2}{3},$ and that $\delta_{C_\ell^k}\leq\frac{2}{3}$ for every sufficiently large $\ell$ in terms of $k$. They also established stronger lower bounds on $\delta_{C_\ell^k}$ when $k\nmid\ell$, showing that $\delta_{C_\ell^k}\geq\frac{1}{2}+\frac{1}{4(\ell-1)}$, with further improvements under certain arithmetic conditions on $k$ and $\ell$~\cite[Corollary~2.4]{LPS}. They further asked whether $\delta_{\mathrm{cycle}}^k> \frac{1}{2}$ for some $k\geq 4$~\cite[Question~11.1]{LPS}. In this paper, we answer this question in the negative by showing that for every $k\geq 4$, $\delta_{\mathrm{cycle}}^k=\frac{1}{2}$. Moreover, we show that for every $k\geq4$, $\delta_{C_\ell^k}=\frac12+o(1)$, where $o(1)$ denotes a quantity tending to zero as $\ell$ tends to infinity.

A closely related problem concerns tight Euler tours in hypergraphs. A \emph{tight Euler tour} of a $k$-graph $G$ is a cyclic sequence of vertices of $G$, with repetitions allowed, such that every $k$ consecutive vertices form an edge of $G$ and every edge of $G$ occurs exactly once. As with tight cycle decompositions, $k$-vertex-divisibility is a necessary condition for the existence of a tight Euler tour. The \emph{minimum codegree threshold for tight Euler tours}, denoted by $\delta_{\mathrm{Euler}}^k$, is the infimum of all $\alpha\in[0,1]$ such that for every $\varepsilon>0$, there exists an integer $n_0=n_0(k,\ell,\alpha,\varepsilon)$ such that for every $n\geq n_0$, every $k$-vertex-divisible $k$-graph $G$ on $n$ vertices with $\delta_{k-1}(G)\geq(\alpha+\varepsilon)n$ admits a tight Euler tour. For $k=2$, the classical characterization of Eulerian graphs implies that $\delta_{\mathrm{Euler}}^2=\frac{1}{2}$. In 2020, Glock, Joos, K\"uhn and Osthus~\cite{GJKO} conjectured that for every $k\geq 3$, $\delta_{\mathrm{Euler}}^k\leq\frac{1}{2}$. In 2023, Piga and Sanhueza-Matamala~\cite{PS} disproved the conjecture for $k=3$ by showing that $\delta_{\mathrm{Euler}}^3=\frac{2}{3}$. In 2024, Lo, Piga and Sanhueza-Matamala ~\cite[Theorem~1.5]{LPS} established that for every $k\geq 3$, $\delta_{\mathrm{Euler}}^k=\delta_{\mathrm{cycle}}^k$. As a direct consequence, our result establishes the conjecture for all remaining values of $k$ by showing that for every $k\geq 4$, $\delta_{\mathrm{Euler}}^k=\frac{1}{2}$.

\subsection{Our results}
Our main theorem is as follows.
\begin{thm}\label{thm:main}
    For every integer $k\geq4$ and every $\varepsilon>0$, there exists an integer $\ell_0=\ell_0(k,\varepsilon)$ such that for every integer $\ell\geq\ell_0$, $\delta_{C_\ell^k}\leq\frac12+\varepsilon.$ In particular, $\delta_{\mathrm{cycle}}^k =\delta_{\mathrm{Euler}}^k=\inf_{\ell>k}\delta_{C_\ell^k} =\frac{1}{2}$.
\end{thm}
Note that the second assertion follows immediately from the first and the inequalities $\frac{1}{2}\leq\delta_{\mathrm{cycle}}^k =\delta_{\mathrm{Euler}}^k \leq\inf_{\ell>k}\delta_{C_\ell^k}$, established in~\cite[Theorem~1.5]{LPS}. Together with the classical results for $k=2$ and the results of Piga and Sanhueza-Matamala~\cite{PS} for $k=3$, Theorem~\ref{thm:main} completes the determination of $\delta_{\mathrm{cycle}}^k$ and $\delta_{\mathrm{Euler}}^k$ for every $k\geq 2$.

The proof follows the framework of iterative absorption. We first choose a sequence of nested vertex sets, then reserve an absorbing subgraph, and finally use a $C_\ell^k$-packing to cover all edges outside the smallest vertex set. The remaining edges are absorbed by the reserved subgraph. The main difficulty lies in the absorption step. Our main new ingredient is the switching lemma, which allows us to construct a collection of closed oriented walks while introducing only a bounded number of auxiliary edges. This enables us to construct the required absorber under the minimum common codegree condition.

The rest of the paper is organized as follows. In Section~\ref{sec:not}, we introduce the notation and reduce the main theorem to three key lemmas. In Section~\ref{sec:vortex}, we prove the vortex lemma and the cover lemma. In Section~\ref{sec:absorption}, we prove the absorption lemma. Finally, we give some concluding remarks in Section~\ref{sec:con}.

\section{Preliminaries}\label{sec:not}

\subsection{Notation}
For a positive integer $n$, let $[n]:=\{1,\ldots,n\}$. We use $\sqcup$ to denote disjoint union. For positive functions $f(n)$ and $g(n)$, we write $f(n)=O(g(n))$ if there exist a constant $C>0$ and an integer $n_0$ such that $|f(n)|\leq Cg(n)$ for every $n\geq n_0$, and $f(n)=\Omega(g(n))$ if there exist a constant $C>0$ and an integer $n_0$ such that $f(n)\geq Cg(n)$ for every $n\geq n_0$. Subscripts indicate the parameters on which the implicit constants may depend.

Let $G$ be a $k$-graph and $U\subseteq V(G)$. Let $G[U]$ denote the subgraph of $G$ induced by $U$. For $1\le i\le k-1,$ let $\Delta_{i}(G)$ denote the maximum $i$-degree of $G$, i.e. $\Delta_i(G):=\max\{d_G(S):S\subseteq V(G), |S|=i\}$. The \emph{minimum common codegree} of $G$ in $U$ is defined as $\delta^{(2)}_{k-1}(G,U):= \min_{S,T\in\binom{V(G)}{k-1}} |N_G(S)\cap N_G(T)\cap U|.$ We simply write $\delta^{(2)}_{k-1}(G)$ for $\delta^{(2)}_{k-1}(G,V(G))$. For spanning subgraphs $H,H_1,H_2\subseteq G$, we define $G\setminus H$, $H_1\cup H_2$ and $H_1\cap H_2$ by the corresponding operations on their edge sets, keeping the vertex set $V(G)$ unchanged. A \emph{matching} in $G$ is a collection of pairwise vertex-disjoint edges of $G$. A matching is \emph{perfect} if it covers every vertex of $G$. An \emph{ordered edge} of $G$ is an ordering of the vertices of an edge of $G$. We identify an ordered edge with its underlying edge whenever the ordering is irrelevant. For an ordered edge $e=(x_1,\ldots,x_k)$, let $e^-:=(x_1,\ldots,x_{k-1})$ and $e^+:=(x_2,\ldots,x_k)$. For an ordered tuple $X$, let $|X|$ denote its length and $(X)_i$ its $i$-th entry. We write $XY$ for the concatenation of two ordered tuples $X$ and $Y$. Unless otherwise specified, an ordered tuple consists of distinct vertices. When discussing containment or disjointness, we identify an ordered tuple with the set of its entries. A \emph{tight path} of length $t$ in $G$ is a sequence of distinct vertices $v_1,\ldots,v_{t+k-1}$ such that $\{v_i,\ldots,v_{i+k-1}\}\in E(G)$ for every $i\in[t]$. A \emph{tight walk} of length $t$ in $G$ is a sequence of ordered edges $e_1,\ldots,e_t$ of $G$ such that $e_i^+=e_{i+1}^-$ for every $i\in[t-1]$. A \emph{tight trail} is a tight walk whose underlying edges are pairwise distinct. A tight walk or trail $e_1,\ldots,e_t$ is \emph{closed} if $e_t^+=e_1^-$. An \emph{oriented walk} of length $t$ in a $k$-graph $G$ is a sequence of ordered $(k-1)$-tuples $X_0,\ldots,X_t$ such that for every $i\in[t]$, there exists an ordered edge $e_i$ of $G$ satisfying either $X_{i-1}=e_i^-$ and $X_i=e_i^+$, or $X_{i-1}=e_i^+$ and $X_i=e_i^-$. We say that $e_i$ is traversed in the \emph{forward direction} in the former case and in the \emph{backward direction} in the latter case. An oriented walk is \emph{closed} if $X_0=X_t$. When taking unions or discussing containment, we identify tight paths and tight trails with their underlying hypergraphs.

\subsection{Proof overview}
The key ingredient in the proof of Theorem~\ref{thm:main} is the following decomposition result under a minimum common degree condition.
\begin{thm}\label{thm:key}
    Let $k\geq4$ be an integer and let $0<c<\frac{1}{2}$. There exists an integer $\ell_0=\ell_0(k,c)$ such that for every integer $\ell\geq\ell_0$, there exists an integer $n_0=n_0(k,c,\ell)$ with the following property. Every $C_\ell^k$-divisible $k$-graph $G$ on $n\geq n_0$ vertices satisfying $\delta^{(2)}_{k-1}(G)\geq cn$ admits a $C_\ell^k$-decomposition.
\end{thm}
Before proving Theorem~\ref{thm:key}, we show how it implies Theorem~\ref{thm:main} by relating $\delta^{(2)}_{k-1}(G)$ to $\delta_{k-1}(G)$.
\begin{proof}[Proof of Theorem~\ref{thm:main}]
    Fix $k\geq4$ and $\varepsilon>0$. Since $\delta_{C_\ell^k}\leq1$, we may assume that $\varepsilon<\frac{1}{2}$. Let $\ell_0=\ell_0(k,\varepsilon)$ be the integer given by Theorem~\ref{thm:key} with $c=\varepsilon$. Fix an integer $\ell\geq\ell_0$ and let $n$ be sufficiently large in terms of $k,\ell$ and $\varepsilon$. Let $G$ be a $C_\ell^k$-divisible $k$-graph on $n$ vertices satisfying $\delta_{k-1}(G)\geq(\frac12+\varepsilon)n$. Then $\delta^{(2)}_{k-1}(G) \geq2\delta_{k-1}(G)-n \geq2\varepsilon n.$ By Theorem~\ref{thm:key}, $G$ admits a $C_\ell^k$-decomposition. Hence $\delta_{C_\ell^k}\leq\frac12+\varepsilon$, as desired.
\end{proof}
It therefore remains to prove Theorem~\ref{thm:key}. We first present three key lemmas used in the proof of Theorem~\ref{thm:key}, corresponding to the three main steps of iterative absorption: choosing nested vertex sets, reserving absorbers and covering the remaining edges. We begin by choosing a sequence of nested vertex sets that preserves the minimum common codegree condition at each level.

\begin{lem}[Vortex lemma]\label{lem:vortex}
    Let $k\geq 2$ be an integer and let $0<c,\alpha<1$. There exists an integer $M_0=M_0(k,c,\alpha)$ such that for every integer $M\geq M_0$, there exists an integer $n_0=n_0(k,c,\alpha,M)$ with the following property. Let $G$ be a $k$-graph on $n\geq n_0$ vertices satisfying $\delta^{(2)}_{k-1}(G)\geq cn$. Then there exist nested vertex sets $V(G)=U_0\supseteq U_1\supseteq\cdots\supseteq U_r$ such that the following statements hold.
    \begin{itemize}
        \item[$(V_1)$] $|U_{i+1}|=\lfloor\alpha|U_i|\rfloor$ for every $0\leq i<r$, and $M\leq |U_r|<\frac{M+1}{\alpha}$;

        \item[$(V_2)$] $\delta^{(2)}_{k-1}(G[U_i]) \geq\frac{c}{2}|U_i|$ for every $0\leq i<r$;

        \item[$(V_3)$] $\delta^{(2)}_{k-1}(G[U_i],U_{i+1}) \geq\frac{c}{2}|U_{i+1}|$ for every $0\leq i<r$.
    \end{itemize}
\end{lem}

Since the final vertex set $U_r$ has bounded size, we can reserve a bounded subgraph to absorb every possible divisible remainder in $G[U_r]$. The following lemma establishes the existence of such a subgraph under the minimum common codegree condition and is our main technical contribution.

\begin{lem}[Absorption lemma]\label{lem:absorption}
    Let $k\geq 4$, $\ell\geq 2(k^2-k)+1$ and $b\geq 1$ be integers and let $0<c<1$. There exists an integer $n_0=n_0(k,c,\ell,b)$ with the following property. Let $G$ be a $k$-graph on $n\geq n_0$ vertices satisfying $\delta^{(2)}_{k-1}(G)\geq cn$. Let $W\subseteq U\subseteq V(G)$ with $|W|\leq b$ and $|U|\leq \frac{cn}{2}$. Then there exists a subgraph $A$ of $G\setminus G[U]$ such that the following statements hold.
    \begin{itemize}
        \item[$(A_1)$] For every $C_\ell^k$-divisible subgraph $L$ of $G[W]$, there exists a $C_\ell^k$-decomposition of $A\cup L$;
        \item[$(A_2)$] $|E(A)|\leq B$, where $B=B(k,\ell,b)$ is a constant.
    \end{itemize}
\end{lem}
Having reserved the absorbing subgraph $A$, we set $H:=G\setminus A$. We next find a $C_\ell^k$-packing of $H$ covering every edge outside the final set of the vortex, so that the remaining edges can be absorbed by $A$.

\begin{lem}[Cover lemma]\label{lem:iterative-cover}
    Let $k\geq3$ be an integer and let $0<c<1$ and $0<\alpha<\frac{c}{8}$. There exists an integer $\ell_0=\ell_0(k,\alpha)$ such that for every integer $\ell\geq\ell_0$, there exists an integer $M_0=M_0(k,c,\alpha,\ell)$ such that for every integer $M\geq M_0$, there exists an integer $n_0=n_0(k,c,\alpha,\ell,M)$ with the following property. Let $G$ be a $k$-graph on $n\geq n_0$ vertices and let $V(G)=U_0\supseteq U_1\supseteq\cdots\supseteq U_r$ be a sequence of vertex sets satisfying $(V_1)$--$(V_3)$ in Lemma~\ref{lem:vortex}. Let $H$ be a $C_\ell^k$-divisible subgraph of $G$ satisfying $G[U_1]\subseteq H$ and $\Delta_{k-1}(G\setminus H) \leq\frac{c}{16}|U_1|.$ Then there exists a $C_\ell^k$-packing $\mathcal P$ of $H$ covering every edge of $H\setminus H[U_r]$.
\end{lem}

We are now ready to prove Theorem~\ref{thm:key} by combining the three key lemmas.
\begin{proof}[Proof of Theorem~\ref{thm:key}]
    Fix $k\geq4$ and $0<c<\frac{1}{2}$, and set $\alpha:=\frac{c}{16}$. Let $\ell_1=\ell_1(k,\alpha)$ be the integer given by Lemma~\ref{lem:iterative-cover}. Set $\ell_0:=\max\{\ell_1,2(k^2-k)+1\}$ and fix an integer $\ell\geq\ell_0$. Let $M_0^{(1)}=M_0^{(1)}(k,c,\alpha)$ and $M_0^{(2)}=M_0^{(2)}(k,c,\alpha,\ell)$ be the constants given by Lemmas~\ref{lem:vortex} and \ref{lem:iterative-cover}, respectively. Choose an integer $M\geq\max\{M_0^{(1)},M_0^{(2)}\}$, and set $b:=\left\lceil\frac{M+1}{\alpha}\right\rceil.$ Let $n$ be sufficiently large in terms of $k,c,\ell,M$ and $b$. Let $G$ be a $C_\ell^k$-divisible $k$-graph on $n$ vertices satisfying $\delta^{(2)}_{k-1}(G)\geq cn$.

    By Lemma~\ref{lem:vortex}, there exist nested vertex sets $V(G)=U_0\supseteq U_1\supseteq\cdots\supseteq U_r$ satisfying $(V_1)$--$(V_3)$. In particular, $|U_r|<\frac{M+1}{\alpha}\leq b$ and $|U_1|\leq\alpha n<\frac{cn}{2}.$ Applying Lemma~\ref{lem:absorption} with $W=U_r$ and $U=U_1$, we obtain a subgraph $A\subseteq G\setminus G[U_1]$ satisfying $(A_1)$ and $(A_2)$. In particular, $|E(A)|\leq B$, where $B=B(k,\ell,b)$. Taking $L=\emptyset$ in $(A_1)$ shows that $A$ admits a $C_\ell^k$-decomposition. Set $H:=G\setminus A$. Since both $G$ and $A$ are $C_\ell^k$-divisible, so is $H$. Moreover, $G[U_1]\subseteq H$ and $\Delta_{k-1}(G\setminus H) =\Delta_{k-1}(A) \leq |E(A)| \leq B \leq\frac{c}{16}|U_1|,$ where the last inequality holds for sufficiently large $n$. Thus, $H$ satisfies the conditions of Lemma~\ref{lem:iterative-cover}. Applying Lemma~\ref{lem:iterative-cover}, we obtain a $C_\ell^k$-packing $\mathcal P_1$ of $H$ covering every edge of $H\setminus H[U_r]$. Let $L$ be the subgraph of $H$ whose edge set is $E(L):=E(H)\setminus \bigcup_{C\in\mathcal P_1}E(C).$ Then $L\subseteq H[U_r]\subseteq G[U_r]$. Since $H$ is $C_\ell^k$-divisible and every member of $\mathcal P_1$ is a copy of $C_\ell^k$, $L$ is also $C_\ell^k$-divisible. Finally, applying $(A_1)$ to this $L$, we obtain a $C_\ell^k$-decomposition $\mathcal P_2$ of $A\cup L$. Consequently, $\mathcal P_1\cup\mathcal P_2$ is a $C_\ell^k$-decomposition of $G$.
\end{proof}
It remains to establish Lemmas~\ref{lem:vortex}, \ref{lem:absorption} and \ref{lem:iterative-cover}, which will be proved in the following sections.

\section{Proofs of the Vortex and Cover Lemmas}\label{sec:vortex}

In this section, we give proofs of Lemmas~\ref{lem:vortex} and~\ref{lem:iterative-cover}.

\subsection{Proof of the Vortex Lemma}
We will use the following standard Chernoff bounds.

\begin{lem}[Chernoff bound, {\cite[Theorems~2.1 and~2.10]{JLR}}] \label{lem:chernoff}
    Let $X$ be either a sum of independent Bernoulli random variables or a hypergeometric random variable, and let $\mu:=\mathbb E[X]$. Then for every $0<\varepsilon<1$, $\mathbb P[X\leq(1-\varepsilon)\mu] \leq\exp\left(-\frac{\varepsilon^2\mu}{2}\right),$ and for every $\varepsilon>0$, $\mathbb P[X\geq(1+\varepsilon)\mu] \leq\exp\left(-\frac{\varepsilon^2\mu}{2+\varepsilon}\right).$ In particular, for every $0<\varepsilon<1$, $\mathbb P[|X-\mu|\geq\varepsilon\mu] \leq 2\exp\left(-\frac{\varepsilon^2\mu}{3}\right).$
\end{lem}
To prove Lemma \ref{lem:vortex}, we choose all sets in the vortex from a single random ordering. This allows us to estimate every common neighborhood directly in $G$.
\begin{proof}[Proof of Lemma~\ref{lem:vortex}]
    Let $M$ be sufficiently large in terms of $k,c$ and $\alpha$, and let $n$ be sufficiently large in terms of $k,c,\alpha$ and $M$. Set $N_0:=n$ and $N_{i+1}:=\lfloor\alpha N_i\rfloor$ for every $i\geq 0$. Let $r$ be the largest integer such that $N_r\geq M$. Then $N_{r+1}<M$, and hence $M\leq N_r<(M+1)/\alpha$. Take a uniformly random ordering of $V(G)$ and let $U_i$ consist of its first $N_i$ vertices for every $0\leq i\leq r$. Clearly, $(V_1)$ holds. Moreover, $(V_2)$ holds for $i=0$ by the assumption on $G$, and for $1\leq i<r$ we have $\delta^{(2)}_{k-1}(G[U_i]) \geq\delta^{(2)}_{k-1}(G[U_{i-1}],U_i).$ Thus, it suffices to show that $(V_3)$ holds with positive probability.

    Fix $0\leq i<r$ and two $(k-1)$-sets of positions among the first $N_i$ positions. Expose the vertices at these positions and denote the resulting vertex sets by $S$ and $T$. Let $X:=|N_G(S)\cap N_G(T)\cap U_{i+1}|.$ Since $N_G(S)\cap N_G(T)$ is disjoint from $S\cup T$, all these vertices remain unexposed. Moreover, at least $N_{i+1}-2(k-1)$ positions among the first $N_{i+1}$ positions remain unexposed. Hence, conditional on the exposed vertices, $X$ is hypergeometric with $\mathbb E[X\mid S,T] \geq c(N_{i+1}-2(k-1)) \geq \frac{3c}{4}N_{i+1},$ where the last inequality holds for sufficiently large $M$. By Lemma~\ref{lem:chernoff} with $\varepsilon=1/3$, we have $\mathbb P\left[ X<\frac{c}{2}N_{i+1}\mid S,T \right] \leq\exp\left(-\frac{\mathbb E[X\mid S,T]}{18}\right) \leq\exp\left(-\frac{cN_{i+1}}{24}\right).$ Since this bound holds for every realization of $S$ and $T$, it also holds unconditionally. For each $0\leq i<r$, there are at most $N_i^{2(k-1)}$ choices for the two sets of positions. Since $N_i\leq 2N_{i+1}/\alpha$ and $N_1,\ldots,N_r$ are distinct integers at least $M$, by a union bound, the probability that $(V_3)$ fails is at most
    \begin{align*}\sum_{i=0}^{r-1} N_i^{2(k-1)}e^{-\frac{cN_{i+1}}{24}} \leq\sum_{i=0}^{r-1} \left(\frac{2N_{i+1}}{\alpha}\right)^{2(k-1)} e^{-\frac{cN_{i+1}}{24}} \leq\sum_{s=M}^{\infty} \left(\frac{2s}{\alpha}\right)^{2(k-1)} e^{-\frac{cs}{24}}<1,\end{align*}
    where the last inequality holds for sufficiently large $M$ since the series converges. Hence, there exists an ordering satisfying $(V_1)$--$(V_3)$ simultaneously.
\end{proof}

\subsection{Proof of the Cover Lemma}\label{sec:cover}

To prove Lemma~\ref{lem:iterative-cover}, we use the following cover down lemma of Lo, Piga and Sanhueza-Matamala~\cite{LPS}.

\begin{lem}[{\cite[Lemma~4.2]{LPS}}]\label{lem:cover}
    Let $k\geq3$ be an integer and let $0<\alpha<\frac{1}{2}$. There exists an integer $\ell_0=\ell_0(k,\alpha)$ such that for every integer $\ell\geq\ell_0$ and every $\mu>0$, there exists an integer $n_0=n_0(k,\alpha,\ell,\mu)$ with the following property. Let $H$ be a $k$-graph on $n\geq n_0$ vertices and let $U\subseteq V(H)$ with $|U|=\lfloor\alpha n\rfloor$. Suppose that $\delta^{(2)}_{k-1}(H)\geq2\alpha n$, $\delta^{(2)}_{k-1}(H,U)\geq\alpha|U|$, and $k\mid d_H(v)$ for every $v\in V(H)\setminus U$. Then there exists a subgraph $F$ of $H$ admitting a $C_\ell^k$-decomposition such that $H\setminus H[U]\subseteq F$ and $\Delta_{k-1}(F[U])\leq\mu n$.
\end{lem}

We now prove Lemma~\ref{lem:iterative-cover} by successively applying Lemma~\ref{lem:cover} to cover all edges outside the next set of the vortex, while preserving all edges inside the subsequent set.

\begin{proof}[Proof of Lemma~\ref{lem:iterative-cover}]
    Let $k\geq3$ be an integer and let $0<c<1$ and $0<\alpha<\frac{c}{8}$. Let $\ell_0=\ell_0(k,\alpha)$ be the integer given by Lemma~\ref{lem:cover}, and let $\ell\geq\ell_0$. Set $\mu:=\frac{c\alpha^2}{36}$. Let $M$ be sufficiently large in terms of $k,c,\alpha,\ell$, and let $n$ be sufficiently large in terms of $k,c,\alpha,\ell,M$. Set $U_{r+1}:=\varnothing$. By $(V_1)$, we have $|U_i|\geq M$ for every $0\leq i\leq r$ and $\frac{\alpha}{2}|U_i| \leq |U_{i+1}| \leq\alpha|U_i|$ for every $0\leq i<r$. We construct the required $C_\ell^k$-packing iteratively. Initially, let $H_0:=H$. At step $i$, suppose that $H_i$ is a $C_\ell^k$-divisible spanning subgraph of $G[U_i]$ satisfying $H_i[U_{i+1}]=G[U_{i+1}]$ and $\Delta_{k-1}(G[U_i]\setminus H_i) \leq\frac{c\alpha}{16}|U_i|.$ These properties hold for $i=0$ by the assumptions on $H$ and $|U_1|\leq\alpha|U_0|$. To preserve the edges inside $U_{i+2}$ for subsequent steps, set $J_i:=H_i\setminus H_i[U_{i+2}]$. Passing from $G[U_i]$ to $J_i$ reduces the number of common neighbors of any two $(k-1)$-sets by at most
    \[2\Delta_{k-1}(G[U_i]\setminus H_i) +|U_{i+2}| \leq\frac{c\alpha}{8}|U_i| +\alpha|U_{i+1}|\leq\left(\frac{c}{4}+\alpha\right) |U_{i+1}|\leq\frac{3c}{8}|U_{i+1}|.\]
    Together with $(V_2)$ and $(V_3)$, this yields $\delta^{(2)}_{k-1}(J_i) \geq\frac{c}{2}|U_i| -\frac{3c}{8}|U_{i+1}| \geq2\alpha|U_i|,$ and $\delta^{(2)}_{k-1}(J_i,U_{i+1}) \geq\frac{c}{8}|U_{i+1}| \geq\alpha|U_{i+1}|.$ Moreover, since $H_i$ is $C_\ell^k$-divisible, for every $v\in U_i\setminus U_{i+1}$, we have $k\mid d_{H_i}(v)=d_{J_i}(v)$. Thus, applying Lemma~\ref{lem:cover} to $J_i$ and $U_{i+1}$, we obtain a subgraph $K_i$ admitting a $C_\ell^k$-decomposition such that $H_i\setminus H_i[U_{i+1}] =J_i\setminus J_i[U_{i+1}] \subseteq K_i\subseteq J_i$ and $\Delta_{k-1}(K_i[U_{i+1}])\leq\mu|U_i|$. Set $H_{i+1}:=H_i\setminus K_i$. Since $K_i$ contains every edge of $H_i\setminus H_i[U_{i+1}]$, we have $H_{i+1}\subseteq G[U_{i+1}]$. Moreover, since both $H_i$ and $K_i$ are $C_\ell^k$-divisible, so is $H_{i+1}$. Since $K_i\subseteq J_i$, we also have $H_{i+1}[U_{i+2}] =H_i[U_{i+2}] =G[U_{i+2}].$ Finally,
    \[\Delta_{k-1}(G[U_{i+1}]\setminus H_{i+1}) =\Delta_{k-1}(K_i[U_{i+1}])\leq\mu|U_i|\leq\frac{2\mu}{\alpha}|U_{i+1}|\leq\frac{c\alpha}{16}|U_{i+1}|.\]
    Hence, $H_{i+1}$ satisfies the same conditions as $H_i$, and the construction proceeds. By construction, $K_0,\ldots,K_{r-1}$ are pairwise edge-disjoint, and all edges of $H$ not contained in these subgraphs belong to $H_r\subseteq H[U_r]$. Combining their $C_\ell^k$-decompositions gives the required $C_\ell^k$-packing of $H$.
\end{proof}

\section{Proof of the Absorption Lemma}\label{sec:absorption}

\subsection{Single absorber lemma} We first establish the existence of an absorber
for a single $C_\ell^k$-divisible remainder.
\begin{lem}[Single absorber lemma]\label{lem:absorber}
    Let $k\geq 4$, $\ell\geq 2(k^2-k)+1$ and $m\geq 1$ be integers and let $0<\eta<1$. There exists an integer $n_0=n_0(k,\ell,m,\eta)$ with the following property. Let $H$ and $L$ be edge-disjoint $k$-graphs on the same set of $n\geq n_0$ vertices satisfying $\delta^{(2)}_{k-1}(H)\geq\eta n$ and $|E(L)|\leq m$. If $L$ is $C_\ell^k$-divisible, then there exists a subgraph $A_L$ of $H$ such that both $A_L$ and $A_L\cup L$ admit $C_\ell^k$-decompositions, and $|E(A_L)|\leq B_0$, where $B_0=B_0(k,\ell,m)$ is a constant.
\end{lem}
We now show how Lemma~\ref{lem:absorber} implies Lemma~\ref{lem:absorption} by successively constructing edge-disjoint absorbers for all possible remainders.
\begin{proof}[Proof of Lemma~\ref{lem:absorption}]
    Let $k\geq 4$, $\ell\geq 2(k^2-k)+1$ and $b\geq 1$ be integers. Let $0<c<1$ and $\eta=\frac{c}{4}$. Set $m:=\max\left\{1,\binom{b}{k}\right\}$ and $B:=2^mB_0$, where $B_0=B_0(k,\ell,m)$ is the constant given by Lemma~\ref{lem:absorber}. Let $\mathcal L$ be the family of all $C_\ell^k$-divisible subgraphs of $G[W]$. Fix an arbitrary ordering of $\mathcal L$ and construct the absorbers $A_L$ for $L\in\mathcal L$ successively in this order. For each $L\in\mathcal L$, let $H$ be obtained from $G\setminus G[U]$ by deleting all previously chosen absorbers. Since $|\mathcal L|\leq 2^m$, for sufficiently large $n$ we have $\delta^{(2)}_{k-1}(H) \geq cn-|U|-2B\geq \frac{cn}{4}.$ Since $|E(L)|\leq m$ and $H$ is edge-disjoint from $L$, Lemma~\ref{lem:absorber} gives an absorber $A_L\subseteq H$ with $|E(A_L)|\leq B_0$. Set $A:=\bigsqcup_{L\in\mathcal L}A_L$. Fix any $L\in\mathcal L$. By Lemma~\ref{lem:absorber}, both $A_L\cup L$ and $A_{L'}$ for every $L'\in\mathcal L\setminus\{L\}$ admit $C_\ell^k$-decompositions. Since the absorbers are pairwise edge-disjoint and edge-disjoint from $L$, we have $A\cup L=(A_L\cup L)\sqcup \bigsqcup_{L'\in\mathcal L\setminus\{L\}}A_{L'}.$ The union of these decompositions is therefore a $C_\ell^k$-decomposition of $A\cup L$, proving $(A_1)$. Moreover, $|E(A)|\leq 2^mB_0=B$, proving $(A_2)$.
\end{proof}
It remains to prove Lemma~\ref{lem:absorber}. For this purpose, we first construct a decomposable subgraph $A_0$ such that $A_0\cup L$ forms a closed trail, together with another decomposable closed trail of the same length.
\begin{lem}[Closed tight trail lemma]\label{lem:closed-trail}
    Let $k\geq 4$, $\ell\geq 2(k^2-k)+1$ and $m\geq 1$ be integers and let $0<\eta<1$. There exists an integer $n_0=n_0(k,\ell,m,\eta)$ with the following property. Let $H$ and $L$ be edge-disjoint $k$-graphs on the same set of $n\geq n_0$ vertices satisfying $\delta^{(2)}_{k-1}(H)\geq\eta n$ and $1\leq |E(L)|\leq m$. If $L$ is $C_\ell^k$-divisible, then there exist a subgraph $A_0$ of $H$ and two vertex-disjoint closed tight trails $T$ and $T'$ satisfying the following statements.
    \begin{itemize}
        \item[$(T_1)$] $T=A_0\cup L$ and $T'\subseteq H$;

        \item[$(T_2)$] Both $A_0$ and $T'$ admit $C_\ell^k$-decompositions;

        \item[$(T_3)$] $|E(T)|=|E(T')|\leq B_1$, where $B_1=B_1(k,\ell,m)$ is a constant.
    \end{itemize}
\end{lem}
Having constructed two vertex-disjoint closed tight trails of the same length, we next find a common subgraph that completes either of them to a $C_\ell^k$-decomposable graph.
\begin{lem}[Trail transformation lemma]\label{lem:transform}
    Let $k\geq 3$, $\ell\geq 2(k^2-k)+1$ and $t\geq 1$ be integers and let $0<\eta<1$. There exists an integer $n_0=n_0(k,\ell,t,\eta)$ with the following property. Let $H$ be a $k$-graph on $n\geq n_0$ vertices satisfying $\delta^{(2)}_{k-1}(H)\geq\eta n$. Let $T$ and $T'$ be two vertex-disjoint closed trails of length $t$ on vertices of $H$. Then there exists a subgraph $R$ of $H$ edge-disjoint from $T\cup T'$ such that both $T\cup R$ and $T'\cup R$ admit $C_\ell^k$-decompositions, and $|E(R)|=(\ell-1)t$.
\end{lem}

We now combine Lemmas~\ref{lem:closed-trail} and~\ref{lem:transform} to prove Lemma~\ref{lem:absorber}.
\begin{proof}[Proof of Lemma~\ref{lem:absorber}]
    Let $k\geq 4$, $\ell\geq 2(k^2-k)+1$ and $m\geq 1$ be integers and let $0<\eta<1$. Let $n$ be sufficiently large in terms of $k,\ell,m$ and $\eta$. If $E(L)=\varnothing$, take $A_L=\varnothing$. Thus, we may assume that $1\leq |E(L)|\leq m$. By Lemma~\ref{lem:closed-trail}, there exist a subgraph $A_0$ of $H$ and two vertex-disjoint closed tight trails $T$ and $T'$ satisfying $(T_1)$--$(T_3)$. In particular, $T=A_0\cup L$ and $T'\subseteq H$, both $A_0$ and $T'$ admit $C_\ell^k$-decompositions, and $t:=|E(T)|=|E(T')|\leq B_1.$ Applying Lemma~\ref{lem:transform} to $T$ and $T'$, we obtain a subgraph $R$ of $H$ edge-disjoint from $T\cup T'$ such that both $T\cup R$ and $T'\cup R$ admit $C_\ell^k$-decompositions, and $|E(R)|=(\ell-1)t$. Set $A_L:=A_0\sqcup T'\sqcup R$. Clearly, $A_L\subseteq H$. Since $A_0$ and $T'\cup R$ admit $C_\ell^k$-decompositions, combining their decompositions gives a $C_\ell^k$-decomposition of $A_L$. Similarly, since $T'$ and $T\cup R$ admit $C_\ell^k$-decompositions, combining their decompositions gives a $C_\ell^k$-decomposition of $A_L\cup L$. Moreover, $|E(A_L)| =|E(A_0)|+t+(\ell-1)t \leq(\ell+1)t \leq(\ell+1)B_1.$ Taking $B_0:=(\ell+1)B_1$, we complete the proof.
\end{proof}
It remains to establish Lemmas~\ref{lem:closed-trail} and~\ref{lem:transform}, which we prove separately in the following subsections.

\subsection{Proof of the Closed Tight Trail Lemma}
\label{sec:closed-trail}

We will use the following result on tight paths due to Lo, Piga and Sanhueza-Matamala~\cite{LPS}.

\begin{lem}[{\cite[Lemma~6.1]{LPS}}]\label{lem:connect}
    Let $k\geq 3$ and $d\geq k^2-k$ be integers and let $0<\eta<1$. There exist a constant $\rho=\rho(k,d,\eta)>0$ and an integer $n_0=n_0(k,d,\eta)$ with the following property. Let $H$ be a $k$-graph on $n\geq n_0$ vertices satisfying $\delta^{(2)}_{k-1}(H)\geq\eta n$. For any two disjoint ordered $(k-1)$-tuples $X,Y$ in $V(H)$, there are at least $\rho n^{d-k+1}$ tight paths of length $d$ from $X$ to $Y$ in $H$.
\end{lem}

\subsubsection{The Switching Lemma}
To prove Lemma~\ref{lem:closed-trail}, we first extend $L$ to a collection of closed oriented walks by introducing a bounded number of auxiliary edges.
\begin{lem}[Switching lemma]\label{lem:switching}
    Let $k\geq4$ and $m\geq1$ be integers and let $0<\eta<1$. There exists an integer $n_0=n_0(k,m,\eta)$ with the following property. Let $H$ and $L$ be edge-disjoint $k$-graphs on the same set of $n\geq n_0$ vertices satisfying $\delta^{(2)}_{k-1}(H)\geq\eta n$ and $1\leq |E(L)|\leq m$. If $L$ is $k$-vertex-divisible, then there exist a subgraph $F$ of $H$ and a collection $\mathcal W$ of closed oriented walks in $F\cup L$ satisfying the following statements.
    \begin{itemize}
        \item[$(S_1)$] Each edge of $L$ is traversed exactly once in $\mathcal W$, in the forward direction;

        \item[$(S_2)$] Each edge of $F$ is traversed exactly twice in $\mathcal W$, once in the forward direction and once in the backward direction, possibly with different orderings;

        \item[$(S_3)$] Each closed oriented walk in $\mathcal W$ contains at least one edge traversed in the backward direction;

        \item[$(S_4)$] $|E(F)|\leq B_2$, where $B_2=B_2(k,m)$ is a constant.
    \end{itemize}
\end{lem}
We now prove Lemma~\ref{lem:closed-trail} by converting the closed oriented walks given by Lemma~\ref{lem:switching} into closed tight trails.
\begin{proof}[Proof of Lemma~\ref{lem:closed-trail}]
    Let $k\geq 4$, $\ell\geq 2(k^2-k)+1$ and $m\geq 1$ be integers and let $0<\eta<1$. Let $n$ be sufficiently large in terms of $k,\ell,m$ and $\eta$. By Lemma~\ref{lem:switching}, there exist a subgraph $F$ of $H$ and a collection $\mathcal W$ of closed oriented walks in $F\cup L$ satisfying $(S_1)$--$(S_4)$.

    Fix an ordered $(k-1)$-tuple $Z$ disjoint from all edges of $F\cup L$. For each edge $e\in E(F)$, order its vertices as in its backward traversal in $\mathcal W$. For each ordered edge $e\in E(F)$, construct a tight path $P_e$ of length $k^2-k$ from $e^+$ to $Z$ and a tight path $Q_e$ of length $\ell-(k^2-k)-1$ from $Z$ to $e^-$ in $H$. Since the end tuples of each path are disjoint and each path has length at least $k^2-k$, by Lemma~\ref{lem:connect}, we can successively choose these paths so that their sets of internal vertices are pairwise disjoint and avoid $Z$ and all vertices incident with edges of $F\cup L$. For each ordered edge $e\in E(F)$, concatenating $e$, $P_e$ and $Q_e$ gives a copy of $C_\ell^k$. Let $A_0$ be the subgraph of $H$ with $E(A_0):=\bigsqcup_{e\in E(F)} \big(\{e\}\sqcup E(P_e)\sqcup E(Q_e)\big).$ Then $A_0$ admits a $C_\ell^k$-decomposition. Moreover, $A_0\subseteq H$ and $|E(A_0)|=\ell|E(F)|$. For each oriented walk in $\mathcal W$, replace every ordered edge $e$ traversed in the backward direction by the concatenation of $P_e$ and $Q_e$, and keep every ordered edge traversed in the forward direction unchanged. By $(S_1)$ and $(S_2)$, the resulting closed tight trails cover every edge of $A_0\cup L$ exactly once. By $(S_3)$, each of these trails passes through the ordered tuple $Z$. Concatenating these trails at $Z$ gives a closed tight trail $T=A_0\cup L$.

    Set $t:=|E(T)|=\ell|E(F)|+|E(L)|$. Since $L$ is $C_\ell^k$-divisible, we have $\ell\mid t$. Choose pairwise disjoint ordered $(k-1)$-tuples $Z',X_1,\ldots,X_{\frac{t}{\ell}}$ outside $V(T)$. For each $i\in\left[\frac{t}{\ell}\right]$, construct a tight path from $Z'$ to $X_i$ of length $k^2-k$ and a tight path from $X_i$ to $Z'$ of length $\ell-(k^2-k)$ in $H$. By Lemma~\ref{lem:connect}, we can successively choose these paths so that their sets of internal vertices are pairwise disjoint and avoid $V(T)$ and all prescribed tuples. Concatenating the two paths for each $i$ gives a copy of $C_\ell^k$. These cycles are pairwise edge-disjoint and contain the same ordered tuple $Z'$. Concatenating them at $Z'$ gives a closed tight trail $T'$. By construction, $T'\subseteq H$ is vertex-disjoint from $T$ and admits a $C_\ell^k$-decomposition. Moreover, by $(S_4)$, $|E(T)|=|E(T')| =\ell|E(F)|+|E(L)| \leq\ell B_2+m.$ Taking $B_1:=\ell B_2+m$, we obtain $(T_1)$--$(T_3)$, completing the proof.
\end{proof}

\subsubsection{Proof of the Switching Lemma}
The proof proceeds by choosing an ordering of each edge of $L$ and then constructing auxiliary oriented walks to match their initial and terminal tuples one position at a time.

\begin{proof}[Proof of Lemma~\ref{lem:switching}]
    Let $k\geq4$ and $m\geq1$ be integers and let $0<\eta<1$. Let $n$ be sufficiently large in terms of $k,m$ and $\eta$. We first order the vertices of each edge of $L$ so that every vertex occurs equally often in each of the $k$ positions.

    Let $D$ be the incidence graph of $L$, that is, the bipartite graph with parts $V(L)$ and $E(L)$ in which $v\in V(L)$ and $e\in E(L)$ are adjacent if and only if $v\in e$. Since $k\mid d_L(v)$ for every $v\in V(L)$, we partition the neighborhood of each $v$ in $D$ into $d_L(v)/k$ sets of size $k$ and replace $v$ by $d_L(v)/k$ copies, one for each set, with that set as its neighborhood. Denote the resulting bipartite graph by $D'$. Every copy of $v$ has degree $k$, while the degree of each $e\in E(L)$ remains $k$. Thus, $D'$ is $k$-regular. By Hall's theorem, there exists a decomposition of $D'$ into $k$ perfect matchings $M_1,\ldots,M_k$. We use these perfect matchings to determine the ordering of each edge of $L$. For each $e\in E(L)$ and $i\in[k]$, let $x_i(e)$ be the vertex of $e$ whose copy is matched to $e$ in $M_i$. Since $M_1,\ldots,M_k$ partition the edges of $D'$, we obtain an ordering $e=(x_1(e),\ldots,x_k(e))$ for each $e\in E(L)$. Moreover, since each vertex $v\in V(L)$ has $d_L(v)/k$ copies and each copy is covered exactly once by each $M_i$, we have for every $v\in V(L)$ and $i\in[k]$, $|\{e\in E(L):x_i(e)=v\}| =\frac{d_L(v)}{k}$.

    With these orderings, regard each ordered edge $e=(x_1(e),\ldots,x_k(e))$ of $L$ as an oriented walk of length one from $e^-=(x_1(e),\ldots,x_{k-1}(e))$ to $e^+=(x_2(e),\ldots,x_k(e)).$ Denote the collection of these oriented walks by $\mathcal R_0$. By the construction of the orderings, for every $v\in V(L)$ and $i\in[k-1]$, we have $|\{e\in E(L):(e^-)_i=v\}| =\allowbreak|\{e\in E(L):x_i(e)=v\}|=\allowbreak\frac{d_L(v)}{k}=\allowbreak|\{e\in E(L):x_{i+1}(e)=v\}|=\allowbreak|\{e\in E(L):(e^+)_i=v\}|.$ Thus, the initial and terminal tuples in $\mathcal{R}_0$ have the same multiset of entries in each position. This will help to connect these oriented walks. We then establish two claims, which provide the key switching operations for the iterative construction of the required closed oriented walks and will be proved in the next subsubsection.

    \begin{claim}\label{claim:swt1}
        Let $X\subseteq V(H)$ with $1\leq |X|\leq k-2$, and let $P,Q$ be two orderings of $X$. Let $S,T$ be ordered tuples of length $k-1-|X|$ in $V(H)\setminus X$. Then there exist two oriented walks in $H$, the first with initial tuple $PS$ and terminal tuple $PT$, and the second with initial tuple $QT$ and terminal tuple $QS$, such that they use the same set of edges, each of which is traversed exactly once in each direction, possibly with different orderings. Moreover, the two oriented walks together use at most $C_1=C_1(k)$ distinct edges.
    \end{claim}

    \begin{claim}\label{claim:swt2}
        Let $x,y\in V(H)$ be distinct vertices, and let $A,B$ be ordered $(k-2)$-tuples of distinct vertices in $V(H)\setminus\{x,y\}$. Then there exist two oriented walks $W_1,W_2$ in $H$, with initial and terminal tuples $xA,yA$ and $yB,xB$, respectively, and a collection $\mathcal C$ of additional closed oriented walks in $H$. Let $\mathcal W:=\{W_1,W_2\}\cup\mathcal C$. Every edge appearing in $\mathcal W$ is traversed exactly once in each direction, possibly with different orderings, and every oriented walk in $\mathcal W$ contains at least one backward traversal. Moreover, the two specified oriented walks and the additional closed oriented walks together use at most $C_2=C_2(k)$ distinct edges.
    \end{claim}
    We are now ready to construct a collection of closed oriented walks satisfying the required properties iteratively. Initially, let $\mathcal W$ and $P_0$ be empty and $\mathcal{R}_0$ be as defined above. For each $i\in \{0,\dots,k-3\}$, suppose we have constructed a collection of oriented walks $\mathcal{R}_i$ such that every initial and terminal tuple of an oriented walk in $\mathcal R_i$ has the common prefix $P_i$, where $|P_i|=i$ and for every $j\in\{i+1,\ldots,k-1\}$, the multisets of entries in position $j$ among the initial tuples and the terminal tuples of $\mathcal R_i$ are identical. These properties hold for $i=0$ by the choice of the orderings of the edges of $L$. Then we construct $\mathcal{R}_{i+1}$ as follows.

    By the second property, we can pair the terminal tuples of oriented walks in $\mathcal R_i$ with the initial tuples so that each pair has the same entry in position $i+1$ such that every initial tuple is matched exactly once. Consider a pair $R,R'\in \mathcal{R}_i$, where the terminal tuple of $R$ and the initial tuple of $R'$ are respectively $P_i x S$ and $P_i x T,$ with $|S|=|T|=k-2-i$. Applying Claim \ref{claim:swt1} with prefix orderings $P_i x$ and $xP_i$, and suffixes $S,T$, we obtain two oriented walks. The first has initial and terminal tuples $P_i x S$ and $P_i x T$, respectively, while the second has initial and terminal tuples $xP_i T$ and $xP_i S$, respectively. The first oriented walk connects $R$ to $R'$. Since every oriented walk is paired exactly once as both a preceding and a succeeding walk, we can concatenate the walks in $\mathcal R_i$ with the corresponding first walks from Claim \ref{claim:swt1} to obtain a collection of closed oriented walks. Add these walks to $\mathcal W$.

    We next use the second oriented walks from Claim~\ref{claim:swt1} to construct $\mathcal R_{i+1}$. Choose a vertex $p_{i+1}\in V(H)$ outside all previously used vertices. For each pair $R,R'\in\mathcal R_i$ as above, applying Claim~\ref{claim:swt2} with vertices $p_{i+1},x$ and ordered tuples $P_iT,P_iS$, we obtain two oriented walks. The first has initial and terminal tuples $p_{i+1}P_iT$ and $xP_iT$, respectively, while the second has initial and terminal tuples $xP_iS$ and $p_{i+1}P_iS$, respectively. We add the additional closed oriented walks provided by Claim~\ref{claim:swt2} to $\mathcal W$. Concatenating the first walk from Claim~\ref{claim:swt2}, the second walk from Claim~\ref{claim:swt1}, and the second walk from Claim~\ref{claim:swt2}, in this order, gives an oriented walk with initial tuple $p_{i+1}P_iT$ and terminal tuple $p_{i+1}P_iS$. Let $\mathcal R_{i+1}$ be the collection of these oriented walks and set $P_{i+1}:=p_{i+1}P_i$. By construction, every initial and terminal tuple of a walk in $\mathcal R_{i+1}$ has the common prefix $P_{i+1}$, where $|P_{i+1}|=i+1$. Moreover, since every initial and terminal tuple in $\mathcal R_i$ is paired exactly once and its entries in positions $j\in\{i+2,\ldots,k-1\}$ remain unchanged in the corresponding new tuple, the multisets of entries in these positions among the initial and terminal tuples of $\mathcal R_{i+1}$ are identical. Thus, both properties are preserved at level $i+1$.

    After $k-2$ rounds, every initial and terminal tuple in $\mathcal R_{k-2}$ has the common prefix $P_{k-2}$ of length $k-2$. By the second property, the multisets of their last entries are identical. Hence, we can pair the terminal tuples with identical initial tuples, counting multiplicities. For each pair $R,R'$, the terminal tuple of $R$ coincides with the initial tuple of $R'$. Thus, concatenating the walks in $\mathcal R_{k-2}$ according to these pairings gives a collection of closed oriented walks. Add these walks to $\mathcal W$.

    We next verify $(S_1)$--$(S_4)$. Let $F$ be the subgraph of $H$ consisting of all auxiliary edges introduced in the above construction. Since every oriented walk in $\mathcal R_0$ is used exactly once and all auxiliary edges belong to $H$, every edge of $L$ is traversed exactly once in the forward direction in $\mathcal W$. Thus, $(S_1)$ holds. By construction, every oriented walk obtained from Claims~\ref{claim:swt1} and \ref{claim:swt2} is used exactly once in forming $\mathcal W$. Since distinct applications of the claims introduce disjoint sets of auxiliary edges, every edge of $F$ is traversed exactly once in each direction, proving $(S_2)$. Every closed oriented walk in $\mathcal W$ either contains an oriented walk from Claim~\ref{claim:swt1} or Claim~\ref{claim:swt2}, or is an additional closed oriented walk provided by Claim~\ref{claim:swt2}. In either case, it contains at least one backward traversal, proving $(S_3)$. Finally, since $|\mathcal R_i|=|E(L)|\leq m$ for every $i$, each claim is applied at most $(k-2)m$ times. As each application introduces a bounded number of auxiliary edges depending only on $k$, we have $|E(F)|\leq B_2$ for some constant $B_2=B_2(k,m)$, proving $(S_4)$. This completes the proof.
\end{proof}

\subsubsection{Proofs of Claims~\ref{claim:swt1} and \ref{claim:swt2}}

\begin{proof}[Proof of Claim \ref{claim:swt1}]
    Let $s:=k-1-|X|$. We first assume that $S$ and $T$ are disjoint. We successively choose $s$ new vertices $w_1,\ldots,w_s\in V(H)$ as follows. For each $j\in[s]$, choose $w_j$ from the common neighborhood of the first $k-1$ vertices of $w_{j-1}\cdots w_1PS$ and $w_{j-1}\cdots w_1PT$. Since $\delta^{(2)}_{k-1}(H)\geq\eta n$ and the number of previously used vertices is bounded, such a choice is always possible. Set $W:=(w_s,\ldots,w_1)$. Then $WPS$ and $WPT$ are two tight paths of $H$ with length $s$. Every edge of either path contains all vertices of $X$ and at least one vertex of its respective suffix $S$ or $T$. Since $S$ and $T$ are disjoint, the two paths are edge-disjoint. Moreover, replacing $P$ by $Q$ preserves their respective edge sets. Traversing $WPS$ backwards and $WPT$ forwards gives the first oriented walk, while traversing $WQT$ backwards and $WQS$ forwards gives the second. They use the same set of $2s$ edges, each traversed once in each direction.

    For general $S,T$, choose an ordered $s$-tuple $U\subseteq V(H)$ disjoint from $X\cup S\cup T$. Apply the disjoint case with suffixes $S,U$, using a fresh set of auxiliary vertices, and denote the resulting oriented walks by $R_1,R_2$, with initial and terminal tuples $PS,PU$ and $QU,QS$, respectively. Apply the disjoint case again with suffixes $U,T$, using new auxiliary vertices, and denote the resulting oriented walks by $R_3,R_4$, with initial and terminal tuples $PU,PT$ and $QT,QU$, respectively. Concatenate $R_1$ with $R_3$ at their common tuple $PU$, and $R_4$ with $R_2$ at their common tuple $QU$. The resulting oriented walks have initial and terminal tuples $PS,PT$ and $QT,QS$, respectively. In each application, the two oriented walks together traverse every auxiliary edge exactly once in each direction. Moreover, every auxiliary edge contains at least one of the new vertices chosen in that application. Since the two applications use disjoint sets of new vertices, their auxiliary edge sets are disjoint. Thus, concatenation preserves the required traversal property. Each application introduces at most $2s$ auxiliary edges, so we may take $C_1=4s\leq4(k-2)$.
\end{proof}

\begin{proof}[Proof of Claim~\ref{claim:swt2}]
    First suppose that $A$ and $B$ share a vertex $a$. Let $T$ and $T'$ be obtained from $A$ and $B$, respectively, by deleting $a$. Since $\delta^{(2)}_{k-1}(H)\geq\eta n$, there are at least $\eta n/2$ choices for a new vertex $z\in V(H)$ such that $xTaz,yTaz\in E(H)$. For each such $z$, there are at least $\eta n/2$ choices for a new vertex $w\in V(H)$ such that $xTzw,yTzw\in E(H)$. Thus, there are at least $(\eta n/2)^2>n$ such ordered pairs $(z,w)$. By the pigeonhole principle, there exist two distinct pairs $(z_1,z_2)$ and $(z_3,z_2)$ with the same second entry. Setting $z_0=z_4:=a$, we have $xTz_iz_{i+1},\,yTz_iz_{i+1}\in E(H)$ for every $i\in\{0,1,2,3\}.$ Consider the following three oriented walks: $W_A:=(xA,Az_1,yA),$ $R_A:=(ayT,yTz_3,Tz_3z_2,xTz_3,axT),$ $S_A:=(xaT,aTz_3,yaT),$ together with two closed oriented walks $(yTz_i,Tz_iz_{i-1},xTz_i, Tz_iz_{i+1},yTz_i),$ for $i\in[2].$ Except for $R_A$, whose first two traversals are forward and last two are backward, all these oriented walks alternate between forward and backward traversals, starting with a forward traversal. Together, they traverse each of the above eight edges exactly once in each direction. Repeating the construction for $B$ with $x,y$ interchanged and using new vertices, we obtain three oriented walks $W_B,R_B,S_B$, with initial and terminal tuples $yB,xB$, $axT',ayT'$ and $yaT',xaT'$, respectively, together with two additional closed oriented walks.

    Applying Claim~\ref{claim:swt1} with prefix orderings $ax,xa$ and suffixes $T,T'$, we obtain two oriented walks with initial and terminal tuples $axT,axT'$ and $xaT',xaT$, respectively. Similarly, applying Claim~\ref{claim:swt1} with prefix orderings $ya,ay$ and suffixes $T,T'$, we obtain two oriented walks with initial and terminal tuples $yaT,yaT'$ and $ayT',ayT$, respectively. Using these four oriented walks, we concatenate $R_A$ and $R_B$ into a closed oriented walk, and similarly concatenate $S_A$ and $S_B$ into another closed oriented walk. Taking $W_1:=W_A$ and $W_2:=W_B$, together with the six closed oriented walks obtained above, gives the required collection.

    Now suppose that $A$ and $B$ are disjoint. Choose an ordered $(k-2)$-tuple $D$ of vertices in $A\cup B$ intersecting both $A$ and $B$. Applying the intersecting case to $A,D$ and then to $D,B$, we obtain four oriented walks with initial and terminal tuples $(xA,yA),$ $(yD,xD),$ $(xD,yD),$ $(yB,xB),$ respectively, together with additional closed oriented walks. Concatenating the second and third oriented walks gives another closed oriented walk. Taking the first and fourth oriented walks as $W_1$ and $W_2$, respectively, gives the required collection. Throughout the construction, all new vertices are chosen outside $A\cup B\cup\{x,y\}$ and all previously used vertices. Since every auxiliary edge contains a new vertex from its own construction, distinct constructions use disjoint edge sets. Thus, every auxiliary edge is traversed exactly once in each direction, and every resulting oriented walk contains at least one backward traversal. Moreover, the intersecting case uses at most $16+2C_1$ distinct edges, so we may take $C_2:=2(16+2C_1)$.
\end{proof}

\subsection{Proof of the Trail Transformation Lemma}
\label{sec:transform}

Using Lemma~\ref{lem:connect}, we construct tight paths between the ordered edges of $T$ and $T'$ so that two different ways of concatenating these paths yield $C_\ell^k$-decompositions of $T\cup R$ and $T'\cup R$, respectively.
\begin{proof}[Proof of Lemma~\ref{lem:transform}]
    Let $e_1,\ldots,e_t$ and $f_1,\ldots,f_t$ be the ordered edges of $T$ and $T'$, respectively. Since $T$ and $T'$ are closed tight trails, for each $i\in[t]$, $e_i^+=e_{i+1}^-$ and $f_i^+=f_{i+1}^-$, where the indices are taken modulo $t$. For each $i\in[t]$, we construct two tight paths in $H$: a tight path $P_i$ of length $k^2-k$ from $e_{i+1}^-$ to $f_i^-$, and a tight path $Q_i$ of length $\ell-(k^2-k)-1$ from $f_i^-$ to $e_i^-$. Since $T$ and $T'$ are vertex-disjoint, the two end tuples of each path are disjoint. Moreover, since $\ell\geq 2(k^2-k)+1$, each path has length at least $k^2-k$. By Lemma~\ref{lem:connect}, for each path of length $d$, there are $\Omega(n^{d-k+1})$ choices, while requiring its internal vertices to avoid a bounded set excludes only $O(n^{d-k})$ choices. Thus, we can successively choose these paths so that their sets of internal vertices are pairwise disjoint and disjoint from $V(T)\cup V(T')$. Since every edge of each path contains an internal vertex, the paths are pairwise edge-disjoint and edge-disjoint from $T\cup T'$. Set $R:=\bigsqcup_{i\in[t]}(P_i\sqcup Q_i).$ Then $R\subseteq H$ and $|E(R)|=(\ell-1)t.$

    We next construct $C_\ell^k$-decompositions of $T\cup R$ and $T'\cup R$, respectively. For each $i\in[t]$, let $C_i$ be the tight cycle obtained by concatenating $e_i$, $P_i$ and $Q_i$, and let $C_i'$ be the tight cycle obtained by concatenating $f_i$, $Q_{i+1}$ and $P_i$. By construction, both $C_i$ and $C_i'$ are copies of $C_\ell^k$ with edge sets $E(C_i)=\{e_i\}\sqcup E(P_i)\sqcup E(Q_i)$ and $E(C_i')=\{f_i\}\sqcup E(Q_{i+1})\sqcup E(P_i),$ respectively, where we identify each ordered edge with its underlying edge. Since $\{C_i:i\in[t]\}$ covers every edge of $T$ and every edge of $R$ exactly once, it is a $C_\ell^k$-decomposition of $T\cup R$. Similarly, $\{C_i':i\in[t]\}$ covers every edge of $T'$ and every edge of $R$ exactly once, giving a $C_\ell^k$-decomposition of $T'\cup R$. This completes the proof.
\end{proof}

\section{Concluding Remarks}\label{sec:con}

\bigskip
\noindent\textbf{Declaration of the use of generative AI.} Generative AI (ChatGPT) was used to assist with language editing and the exploration of ideas. The authors reviewed and revised the AI-assisted content and take responsibility for the manuscript and its results.

\bibliographystyle{plain}
\bibliography{Q1_ref}

@article{GJKO,
  author  = {Glock, S. and Joos, F. and K{\"u}hn, D. and Osthus, D.},
  title   = {{Euler} tours in hypergraphs},
  journal = {Combinatorica},
  volume  = {40},
  number  = {5},
  pages   = {679--690},
  year    = {2020}
}

@misc{GKO,
  author       = {Glock, S. and K{\"u}hn, D. and Osthus, D.},
  title        = {Extremal aspects of graph and hypergraph decomposition problems},
  howpublished = {\emph{Surv. Combin. 2021}, 235--266},
  year         = {2021}
}

@article{JK,
  author  = {Joos, F. and K{\"u}hn, M.},
  title   = {Fractional cycle decompositions in hypergraphs},
  journal = {Random Structures Algorithms},
  volume  = {61},
  number  = {3},
  pages   = {425--443},
  year    = {2022}
}

@article{LPS,
  author  = {Lo, A. and Piga, S. and Sanhueza-Matamala, N.},
  title   = {Cycle decompositions in {$k$}-uniform hypergraphs},
  journal = {J. Combin. Theory Ser. B},
  volume  = {167},
  pages   = {55--103},
  year    = {2024}
}

@article{PS,
  author  = {Piga, S. and Sanhueza-Matamala, N.},
  title   = {Cycle decompositions in {$3$}-uniform hypergraphs},
  journal = {Combinatorica},
  volume  = {43},
  number  = {1},
  pages   = {1--36},
  year    = {2023}
}

@article{BKLO,
  author  = {Barber, B. and K{\"u}hn, D. and Lo, A. and Osthus, D.},
  title   = {Edge-decompositions of graphs with high minimum degree},
  journal = {Adv. Math.},
  volume  = {288},
  pages   = {337--385},
  year    = {2016}
}

@article{BDHMM,
  author  = {Bryant, D. and Dukes, P. and Horsley, D. and Maenhaut, B. and Montgomery, R.},
  title   = {On decomposition thresholds for odd-length cycles and other tripartite graphs},
  journal = {J. Combin. Theory Ser. B},
  volume  = {180},
  pages   = {94--110},
  year    = {2026}
}

@misc{DP,
  author       = {Delcourt, M. and Postle, L.},
  title        = {A proof of {Nash-Williams}' conjecture},
  howpublished = {arXiv:2606.11178},
  year         = {2026}
}

@misc{GH,
  author       = {Granet, B. and Horsley, D.},
  title        = {Determining decomposition thresholds for long odd cycles},
  howpublished = {arXiv:2606.21548},
  year         = {2026}
}

@misc{GHS,
  author       = {Granet, B. and Horsley, D. and Santrio, J. N.},
  title        = {A note on decompositions into {$3$}-chromatic graphs},
  howpublished = {arXiv:2610.41266},
  year         = {2026}
}

@misc{HHW,
  author       = {Hou, J. and Hu, C. and Wang, H.},
  title        = {On decomposition thresholds for odd cycles},
  howpublished = {arXiv:2610.23471},
  year         = {2026}
}

@inproceedings{NW,
  author    = {Nash-Williams, C. St. J. A.},
  title     = {An unsolved problem concerning decomposition of graphs into triangles},
  booktitle = {Combin. Theory Appl. {III}},
  publisher = {North-Holland},
  pages     = {1179--1182},
  year      = {1970}
}

@book{JLR,
  author    = {Janson, S. and {\L}uczak, T. and Ruci{\'n}ski, A.},
  title     = {Random Graphs},
  publisher = {Wiley},
  address   = {New York},
  year      = {2000}
}

\end{document}